\documentclass{amsart}
\usepackage{graphicx} 
\usepackage{amsthm}
\usepackage{amsmath}
\usepackage{amssymb}
\usepackage{appendix}
\usepackage{hyperref}
\newtheorem{lemma}{Lemma}[section]
\newtheorem{theorem}{Theorem}[section]
\newtheorem{corollary}{Corollary}[section]
\newtheorem{conjecture}{Conjecture}[section]

\newcommand{\abs}[1]{\left|#1\right|}
\newcommand{\norm}[1]{\left\|#1\right\|}
\newcommand{\rb}[1]{\left(#1\right)}

\newcommand{\N}{\mathbb{N}}
\newcommand{\Z}{\mathbb{Z}}
\newcommand{\R}{\mathbb{R}}

\usepackage{color}
\usepackage{xcolor}
\definecolor{myred}{rgb}{0.2,0,0}
\definecolor{myblue}{rgb}{0,0,0.6}
\definecolor{mygreen}{rgb}{0,0.2,0}

\title[Gelfond's Polynomial Question for Linear Recurrences]{Gelfond's Polynomial Question for Linear Recurrence Based Expansions}
\author{Michael Drmota}
\address{Institute of Discrete Mathematics and Geometry, TU Wien, Wiedner Hauptstra{\ss}e 8--10, 1040 Vienna, Austria}
\email{michael.drmota@tuwien.ac.at}

\author{Clemens M\"ullner}
\address{Institute of Discrete Mathematics and Geometry, TU Wien, Wiedner Hauptstra{\ss}e 8--10, 1040 Vienna, Austria}
\email{clemens.muellner@tuwien.ac.at}

\author{Jo\"el Rivat}
\address{Universit\'e d'Aix-Marseille, Institut Universitaire de France, Institut de Math\'ematiques de Marseille, CNRS UMR 7373, 163, avenue de Luminy, Case 907, 13288 Marseille Cedex 9, France}
\email{joel.rivat@univ-amu.fr}

\date{\today}



\begin{document}

\maketitle
\begin{abstract}
    We study the distribution of the sum-of-digits function associated with numeration systems defined by linear recurrences along polynomial sequences.
    We prove that, provided the leading coefficient of the recurrence is sufficiently large in terms of the degree of the polynomial, the sum-of-digits function is uniformly distributed in residue classes under a natural coprimality condition. 
    More precisely, we establish the corresponding exponential sum estimates with a power saving. 
    Our approach combines Fourier estimates for products of matrices with bounds for polynomial exponential sums. 
    In the special case of ordinary integer bases, our result removes the primality assumption on the base in an earlier result of Mauduit and the first and third authors.
\end{abstract}

\section{Introduction}

In 1968 A.O. Gelfond \cite{Gelfond1967_1968} formulated several questions 
on the $q$-ary sum-of-digits sum $s_q(n)$, in particular on the (uniform) distribution
of $s_q(n) \bmod m$ along primes and along polynomial sequences:
$s_q(p) \bmod m$ and $s_q(P(n)) \bmod m$. Mauduit and Rivat
solved these conjectures for primes $p$ in 2010 \cite{MR2010}
and for squares $P(x) = x^2$ in 2009 \cite{MR2009}.
Only recently the case of cubic polynomials was solved by Spiegelhofer
\cite{spiegelhofer_cubes}. 
For general (integer) valued polynomials the 
question by Gelfond is widely open. 
There is only a partial result
by Drmota, Mauduit, and Rivat \cite{Drmota2011} showing that we obtain
uniform distribution of $s_q(P(n)) \bmod m$ provided that $q$ is a prime
and sufficiently large, depending on the degree of $P(x)$.

There are only very few results concerning corresponding Gelfond questions
for more general digital expansions. A very well studied digital expansion is
the Zeckendorf expansion, where every non-negative integer is written as the
sum of Fibonacci numbers in a greedy way (which gives a unique expansion and 
can be characterized by the property that there are no consecutive Fibonacci
numbers). The Zeckendorf sum-of-digits functions $s_Z(n)$ is then the number 
of Fibonacci numbers that appear in this (greedy) expansion. Recently it has
been shown by Drmota, M\"ullner, and Spiegelhofer \cite{fibonacci} that
$s_Z(p) \bmod m$ (along primes $p$) is uniformly distributed. It is therefore 
very natural to ask whether the Gelfond questions can be also answered for
the Zeckendorf expansions and even for more general expansions.

Let $G =(G_n)_{n\ge 0}$ be defined by the linear recurrence
\begin{equation}\label{eqGnrec}
    G_n = a_1 G_{n-1} + a_2 G_{n-2} + \cdots + a_d G_{n-d} \qquad (n\ge d),
\end{equation}
where $a_1,\ldots, a_d$ are non-negative integers, with $a_d>0$, satisfying the lexicographic relation
\begin{equation} \label{eqakproperty}
    (a_k,a_{k+1}, \ldots, a_d) \le_{\rm lex} (a_1, a_2, \ldots, a_{d-k+1}) \qquad
(1 < k \le d),
\end{equation}
and initial conditions $G_0 = 1$ and 
\begin{equation} \label{eqinitialcond}
    G_k = a_1 G_{k-1} + a_2 G_{k-2} + \cdots + a_k G_{0} + 1 \qquad (1\le k < d).
\end{equation}
If $d=1$, we additionally assume that $a_1\geq 2$.
Note that the sequence $G = (G_n)_{n\ge 0}$ is strictly increasing
and that $a_1 = \max\{ a_j : 1\le j \le d\}$.

Then every integer $n\ge 0$ can be uniquely represented by
\[
n = \sum_{j\ge 0} \epsilon_j(n) G_j
\]
with integer digits $\epsilon_j(n) \ge 0$ that satisfy the conditions
\[
(\epsilon_k(n),\epsilon_{k-1}(n), \ldots \epsilon_{k-d+1}(n)) <_{\rm lex} (a_1,a_2,\ldots, a_d)
\]
for all $k\ge 0$, where $\epsilon_j(n) = 0$ for $j<0$. This expansion can be recursively obtained by a greedy algorithm.\footnote
{One starts with the largest $G_k \le n$ and re-applies this procedure for $n-G_k$ etc. till 
the procedure terminates.} For example, if $d=1$ and 
$a_1 = q$ then this is precisely the $q$-ary expansion, or if 
$d=2$ and $a_1 = a_2 = 1$ this leads to the Zeckendorf expansion.
The $G$-ary sum-of-digits function $s_G(n)$ is then defined by
\[
s_G(n) = \sum_{j\ge 0} \epsilon_j(n).
\]

With the help of this notion we can formulate the following conjecture 
(extending the Gelfond questions).
\begin{conjecture}
    Suppose that $G =(G_n)_{n\ge 0}$ is a linear recurrence sequence of the 
    above form and $s_G(n)$ the corresponding sum-of-digits function. 
    Suppose that ${\rm gcd}(A-1,m) = 1$, where $A = a_1+\cdots+a_d$. 
    Then the sequences $s_G(p) \bmod m$ (along primes $p$) and 
    $s_G(P(n)) \bmod m$, where $P(x)$ is a positive integer valued and non-constant polynomial,
    are uniformly distributed in residue classes.
\end{conjecture}

In this paper we show that this conjecture is true for $s_G(P(n)) \bmod m$ provided
that $a_1$ is sufficiently large, depending only on the degree of the polynomial $P(x)$.

\begin{theorem}\label{ThMain}
    Let $\alpha$ be a real number, $k\ge 2$ and $d\ge 1$ be integers. Then there exist
    $a_0(k)$ such that, for any non-negative integer coefficients $a_1,\ldots, a_d$ with $a_d > 0$
    satisfying (\ref{eqakproperty}) and such that $a_1 \ge a_0(k)$, the solution
    $G = (G_n)_{n\ge 0}$  of the linear recurrence of the
    form (\ref{eqGnrec}) with initial conditions $G_0 = 1$ and (\ref{eqinitialcond})
    satisfies, for any polynomial $P(x)$ of degree $k$ with
    $P(\mathbb{N}) \subseteq \mathbb{N}$, uniformly for real $\gamma$,
    \[
    \sum_{n\le N} e(\alpha s_G(P(n)) + \gamma n) 
    \ll_{G, P} \log N \cdot  N^{1- \frac{c}{\log (a_1+1)} \|(A-1)\alpha\|^2}
    \]
    for some positive constant $c = c(d,k)$, where $A = a_1+\cdots + a_d$.
\end{theorem}
Clearly this theorem specializes and shows that the sequence
$s_G(P(n)) \bmod m$ is uniformly distributed provided that
${\rm gcd}(A-1,m) = 1$ and $a_1$ is sufficiently large.
Furthermore it also shows that the sequence $\alpha s_G(P(n))$ 
is uniformly distributed modulo $1$ for irrational $\alpha$.

It is an open problem to prove this statement without the assumption
on $a_1$, however, this would include the general Gelfond question 
for the $q$-ary case. It would be, therefore, natural to consider 
$s_G(n^2)$ or $s_G(n^3)$ (since there are already results for squares
and cubes) but this seems to be also a difficult question.

The case of primes is handled in an ongoing work by Jelinek, Spiegelhofer and
Thuswaldner (more or less by extending the approach described in \cite{fibonacci}).
This is also the reason why we focus on the polynomial case in this paper.
Please note that we are actually generalizing the results of 
\cite{Drmota2011} to bases $q$ that are not prime.

We also want to emphasize that we are presenting a novel approach
to Gelfond type questions. The previous results 
\cite{Drmota2011,fibonacci,MR2009,MR2010} rely very much on a digit 
cutting procedure that is handled with the help of the Van der Corput
inequality - and then a proper Fourier analysis is applied.
Although this cutting method reduced the number of digits that had to be handled,
it increased on the other hand the complexity of the problem by introducing
several correlations in the Fourier part.

\section{Fourier terms}

A main ingredent of the proof of Theorem~\ref{ThMain} are Fourier terms of the
following form 
\begin{equation}\label{eqFlambdadef}
    F_\lambda(\alpha,y) = \sum_{0\le u < G_\lambda} e(\alpha s_G(u) + y u )
\end{equation}
that has $G_\lambda$ summands of modulus $1$. Thus, we have the trivial 
upper bound $|F_\lambda(\alpha,y)| \le G_\lambda$. 

The growth order of $G_\lambda$ is of course very well known.
Let $\alpha_0$ denote the dominating root of the characteristic polynomial
$x^d - a_1 x^{d-1} - \ldots - a_d$. Then $\alpha_0$ is positive and real
and we have 
\[
G_n = c \alpha_0^n + O((\alpha_0)^{(1-\delta) n})
\]
for some positive constants $c$ and $\delta$. 
Actually one can show the following useful explicit inequalities 
\[
\alpha_0^{n}\leq G_n \leq \frac{\alpha_0}{\alpha_0-1}\cdot \alpha_0^{n}
\]
 for all $n\in \N$. The fraction in the upper bound is at most $2$ for $a_1\geq 2$. This is very classical in the context ob $\beta$-numerations. See e.g. equation (3.1) in~\cite{Bugeaud2016Uniform}.
Furthermore 
\[
a_1 \leq \alpha_0 < a_1+1.
\]

In order to analyze $F_\lambda(\alpha,y)$ we define (for $n\ge d$ and $1\le j\le d$) the sums
\[
A_{n,j}(\alpha, y) = \sum_{\ell = 0}^{a_j-1}
e\left(  \alpha \left( \sum_{k=1}^{j-1} a_k + \ell  \right)
+ y\left( \sum_{k=1}^{j-1} a_k G_{n-k} + \ell G_{n-j}     \right) \right).
\]
and for $\lambda \ge d$ we define the matrices
\begin{align*}
M_{\lambda}(\alpha,y) &= \left( M_{\lambda;i,j}(\alpha,y) \right)_{1\le i,j\le d}  \\
&=
\left(
\begin{array}{ccccc}
   A_{\lambda,1}(\alpha,y)  & A_{\lambda,2}(\alpha,y)& A_{\lambda,3}(\alpha,y)  & \cdots  & A_{\lambda,d}(\alpha,y)  \\
    1  & 0 & 0 & \cdots & 0 \\
    0 &  1  &  0 &\cdots & 0 \\
    \vdots  &   & \ddots &   & \vdots \\
    0  & 0  &  \cdots & 1 & 0
\end{array}
\right)    
\end{align*}
as well as the producs 
\begin{equation} \label{eqUlambdadef}
U_\lambda(\alpha,y) = M_{\lambda}(\alpha,y) M_{\lambda-1}(\alpha,y) \cdots M_{d}(\alpha,y). 
\end{equation}

The following lemmas collect some properties of these matrices.
\begin{lemma}\label{LeM1}
    Suppose that $F_\lambda(\alpha,y)$ is defined by (\ref{eqFlambdadef}) 
    and the vector ${\bf F}_\lambda(\alpha,y)$ by
    \[
    {\bf F}_\lambda(\alpha,y) = \left( 
    \begin{array}{c}
         F_\lambda(\alpha,y) \\
         F_{\lambda-1}(\alpha,y) \\
         \vdots \\
         F_{\lambda-d+1}(\alpha,y)
    \end{array}\right).
    \]
Then we have
\begin{equation} \label{eqFRrec}
{\bf F}_\lambda (\alpha,y)  =  U_\lambda(\alpha,y) {\bf F}_{d-1}(\alpha,y).    
\end{equation}
\end{lemma}

\begin{proof}
    We observe that $F_\lambda(\alpha,y)$ satisfies the recurrence
    \[
    F_\lambda(\alpha,y) = \sum_{j=1}^d A_{\lambda,j}(\alpha,y) F_{\lambda-j}(\alpha,y),
    \]
    compare with \cite{MT2019}. Thus, we obviously have
    \[
    {\bf F}_\lambda (\alpha,y) = M_{\lambda}(\alpha,y) {\bf F}_{\lambda-1} (\alpha,y).
    \]
    Hence, the lemma follows by induction.
\end{proof}

In a similar way we can study consecutive subproducts of $U_\lambda(\alpha,y)$ with
$\lambda-\mu$ factors:
\begin{equation} \label{eqUmulambdadef}
    U_{\mu,\lambda}(\alpha,y) := M_{\lambda}(\alpha,y) M_{\lambda-1}(\alpha,y) \cdots M_{\mu+1}(\alpha,y).
\end{equation}
The entries of
$U_{\mu,\lambda}(\alpha,y) = (U_{\mu,\lambda;i,j}(\alpha,y))_{1\le i,j\le d}$
satisfy the same kind of recurrence equation as $F_\lambda(\alpha,y)$.

\begin{lemma} \label{LeM2}
    We have for $\lambda > \mu + d$
    \[
    U_{\mu,\lambda;i,j}(\alpha,y) = \sum_{\ell=1}^d A_{\lambda-i+1,\ell}(\alpha,y) 
    U_{\mu,\lambda-\ell;i,j}(\alpha,y).
    \]
    Furthermore, we have for $0\le \ell \le \min\{i-1,\lambda-\mu-1\}$
    \[
    U_{\mu,\lambda;i,j}(\alpha,y) = U_{\mu,\lambda-\ell;i-\ell,j}(\alpha,y)
    \]
\end{lemma}

\begin{proof}
    Let ${\bf V}_{\mu,\lambda;j}(\alpha,y) = (U_{\mu,\lambda;i,j}(\alpha,y))_{1\le i\le d}$
    the $j$-th column of the matrix $U_{\mu,\lambda}(\alpha,y)$. Then we have
    \[
    {\bf V}_{\mu,\lambda;j}(\alpha,y) = M_{\lambda}(\alpha,y) {\bf V}_{\mu,\lambda-1;j}(\alpha,y).
    \]
    Hence, by looking at the first entry the recurrence follows for $i=1$. 
    Furthermore by looking at the other entries it follows that
    $U_{\mu,\lambda;i,j}(\alpha,y) = U_{\mu,\lambda-1;i-1,j}(\alpha,y)$ which implies
    the remaining properties.
\end{proof}


\section{Auxiliary Results}
\subsection{Discrete $L^1$ sums}


We will need the following adaptations of the Sobolev-Gallagher inequality \cite[Lemma 1.2]{montgomery-1971}.

\begin{lemma}[Sobolev-Gallagher inequality]\label{lemma:sobolev-gallagher}
  Let $g: \mathbb{R} \to \mathbb{C}$ be a continuously differentiable $1$-periodic function.
  For any real number $0<\delta\leq 1$ and any real numbers
  $t_1,\ldots,t_r$ which are $\delta$ well spaced modulo $1$,
  we have
  \begin{displaymath}
    \sum_{j=1}^r \abs{g(t_j)}
    \leq
    \frac{1}{\delta} \int_0^1 \abs{g(t)} \, dt
    +
    \frac12 \int_0^1 \abs{g'(t)} \, dt
    .
  \end{displaymath}
\end{lemma}
\begin{proof}
  This is a direct consequence of \cite[Lemma 1.2]{montgomery-1971} in the case of a $1$-periodic function.
\end{proof}

\begin{lemma}\label{le_discrete_sum_local}
    Let $a<b$ and $g: [a,b] \to \mathbb{C}$ be a continuously differentiable function. For any real number $\delta>0$, any integer $r\geq 2$ and any real numbers $t_1, \ldots, t_r \in [a,b]$ which are $\delta$ well spaced, we have
    \begin{align*}
        \sum_{j=1}^{r} \abs{g(t_j)} \leq \frac{2}{\delta} \int_{a}^{b} \abs{g(x)}dx + \int_{a}^{b} \abs{g'(x)} dx.
    \end{align*}
\end{lemma}
\begin{proof}
    Without loss of generality we assume that $t_1<t_2<\ldots < t_r$.
    We subdivide the interval $[a,b]$ by the points $a = x_0 < x_1<\ldots<x_{r-1}<x_r = b$, where we choose $x_i = \frac{t_i+t_{i+1}}{2}$ for $i=1,\ldots, r-1$. Then we have $x_{i+1}-x_i \geq \delta/2$ for all $i=0, \ldots, r-1$ (for the inner points we actually have difference at least $\delta$).
    We use \cite[Lemma 19.1]{montgomery-vaughan-2026} to find
    \begin{align*}
        \abs{g(t_i)} \leq \frac{1}{\delta/2} \int_{x_{i-1}}^{x_{i}} \abs{g(x)} dx + \int_{x_{i-1}}^{x_{i}} \abs{g'(x)} dx.
    \end{align*}
    The result follows immediately by summing over $i = 1,\ldots, r$.
\end{proof}

\begin{lemma}\label{le_discrete_sum_3}
  Let $g$ be a continuously differentiable $1$-periodic function
  and $K\geq 1$ be an integer. 
  For any real number $0<\delta\leq 1$ and any real numbers
  $t_1,\ldots,t_r$ which are $\delta$ well spaced modulo $1$,
  we have
  \begin{displaymath}
    \sum_{j=1}^r
    \sup_{\abs{\varepsilon}\leq K\delta} \abs{g(t_j+\varepsilon)}
    \leq
    \frac{1}{\delta} \int_0^1 \abs{g(t)} \, dt
    +
    \left(2K+\frac12 \right) \int_0^1 \abs{g'(t)} \, dt
    .
  \end{displaymath}
\end{lemma}
\begin{proof}
  For $\abs{\xi}\le K \delta$,
  we have
  \begin{displaymath}
    g\left(t_j+\xi\right)
    =
    g\left(t_j\right)
    +
    \int_0^\xi g'\left(t_j+t\right) \, dt
    ,
  \end{displaymath}
  hence, 
  \begin{displaymath}
    \sup_{\abs{\xi}\le K\delta}
    \abs{g\left(t_j+\xi\right)}
    \leq
    \abs{g\left(t_j\right)}
    +
    \int_{-K\delta}^{K\delta}
    \abs{g'\left(t_j+t\right)} \, dt
    .
  \end{displaymath}
  It follows that
  \begin{displaymath}
    \sum_{j=1}^r
    \sup_{\abs{\xi}\le K\delta}
    \abs{g\left(t_j+\xi\right)}
    \leq
    S_1+    \sum_{-K\leq k < K} S_2(k)
    ,
  \end{displaymath}
  where
  \begin{displaymath}
    S_1
    =
    \sum_{j=1}^r
    \abs{g\left(t_j\right)}
    ,
    \quad
    S_2(k)
    =
    \sum_{j=1}^r
    \int_{k\delta}^{(k+1)\delta }
    \abs{g'\left(t_j+t\right)} \, dt
    .
  \end{displaymath}
  Since the real numbers $t_j$ are $\delta$ well spaced modulo $1$,
  by
  Lemma~\ref{lemma:sobolev-gallagher}
  we get
  \begin{displaymath}
    S_1
    \leq
    \frac{1}{\delta} \int_0^1 \abs{g(t)} \, dt
    +
    \frac12 \int_0^1 \abs{g'(t)} \, dt    
    .
  \end{displaymath}
  Writing
  \begin{displaymath}
    S_2(k)
    =
    \sum_{j=1}^r
    \int_{t_j+k\delta}^{t_j+(k+1)\delta}
    \abs{g'\left(t\right)} \, dt
    ,
  \end{displaymath}
  since the real numbers $t_j$ are $\delta$ well spaced modulo $1$,
  we observe that for
  \begin{math}
    t_j \neq t_{j'}
    ,
  \end{math}
  we have
  \begin{displaymath}
    \norm{
      \left(t_j+\left(k+\frac12\right)\delta\right)
      -
      \left(t_{j'}+\left(k+\frac12\right)\delta\right)
    }
    =
    \norm{t_j - t_{j'}}
    \geq \delta
    ,
  \end{displaymath}
  hence the intervals
  \begin{math}
    \left]t_j+k\delta,
    t_j+(k+1)\delta\right[
  \end{math}
  are disjoint,
  and we get
  \begin{displaymath}
    S_2(k) \leq \int_0^1 \abs{g'\left(t\right)} \, dt
    .
  \end{displaymath}
  Summing $S_2(k)$ over the $2K$ admissible values of $k$,
  and adding the estimate of $S_1$, we get the result.
\end{proof}

\subsection{Exponential Sums}

\begin{lemma}\label{le_H_2}
  Let $P \in \R[x]$ be a polynomial of degree $k\geq 2$ with 
  leading coefficient $b_k$ such that $D = b_k k!\in \N$.
  Let $\alpha \in \R$ be such that $\alpha = a/r + \beta$ with 
  $(a,r) = 1$ and $0<\abs{\beta}<1/r^2$. Then uniformly for $\gamma \in \R$ and $x\geq 2$ we have
  \begin{align*}
    S_{P, x}(\alpha, \gamma) &= \sum_{n \leq x} e(\alpha P(n) + \gamma n)\\
    &\ll_{D, k}
    x (\log x)^{(k-1)^2/2^{k-1}}
    \left(
    \frac{1}{x} + \frac{1}{x^k r \abs{\beta}}
    + r\abs{\beta} + \frac{r}{x^k}
    \right)^{1/2^k}.
  \end{align*}
\end{lemma}
\begin{proof}
  This follows directly from the proof of Maynard in~\cite[Lemma 4.3]{Maynard2022}. 
  We note that after $k-1$ Weyl differencing steps the lower order coefficients, including the additional linear term $\gamma n$, only contribute a constant phase. Furthermore, since $D\in\N$, we have
    \begin{align*}
        \sum_{h\leq x^{k-1}}\tau_{k-1}(h)\min\rb{x,\frac{1}{\norm{D\alpha h}}}
        \leq\sum_{h\leq Dx^{k-1}}\tau_{k-1}(h)\min\rb{x,\frac{1}{\norm{\alpha h}}},
    \end{align*}
    as $\tau_{k-1}(h) \leq \tau_{k-1}(Dh)$.
    The remainder of the proof applies unchanged.
  We also note that although an $\epsilon$-dependence is included in the statement of~\cite[Lemma~4.3]{Maynard2022}, no $\epsilon$-loss occurs in the proof. Furthermore, we keep the exponent $(k-1)^2/2^{k-1}$ of the logarithm, which is not $\leq 1$ for $k=4$.
\end{proof}

\begin{lemma}\label{phi-properties}
  For any integer $k\geq 2$ and any real number $t$
  such that
  \begin{math}
    \norm{t} \leq \frac1k
    ,
  \end{math}
  we have
  \begin{equation}\label{eq:phi-gaussian-upperbound}
    \varphi_k(t)
    := 
    \abs{\sum_{0\leq v < k} e(v t)}
    \leq
    k\ \exp\left(-\,\frac{\pi^2 (k^2-1) \norm{t}^2}{6}\right)
  \end{equation}
  and for any $\delta \in \left[0,\frac{2}{3k}\right]$,
  \begin{equation}\label{eq:phi-large-deviation}
    \max_{\norm{t} \geq \delta} \varphi_k(t) = \varphi_k(\delta).
  \end{equation}
\end{lemma}
\begin{proof}
  The upperbound \eqref{eq:phi-gaussian-upperbound} is an improvement
  of \cite[Lemme 3]{MR2009} which can be found 
  in \cite[Lemme 11]{barat-martin-mauduit-rivat}.
  The upperbound \eqref{eq:phi-large-deviation}
  is \cite[Lemme 5]{MR2009}. 
\end{proof}

\subsection{$L^{\infty}$ norm estimates.}

\begin{lemma}\label{le_infty}
    Suppose that $a_1 \geq 2$ and denote $A = a_1 + \ldots + a_d$. Then there exists a constant $c>0$ depending only on $d$ such that
    \begin{align*}
        \sup_{y\in \R} \abs{F_{\lambda}(\alpha, y)} \ll G_{\lambda} \exp\rb{-c \lambda \norm{(A-1)\alpha}^2}.
    \end{align*}
\end{lemma}
\begin{proof}
    The case $\norm{(A-1)\alpha} = 0$ is trivial, so we assume from now on that $\norm{(A-1)\alpha} \neq 0$.
    We note that
    \begin{align*}
        \abs{M_{n;1,1}(\alpha, y)} &= \abs{\sum_{\ell=0}^{a_1-1} e\rb{\alpha \ell + y\ell G_{n-1}}} = \abs{\varphi_{a_1}(\alpha + y G_{n-1})}. 
    \end{align*}
    Hence, we introduce the notation
    \begin{align*}
        t_j = \alpha + y G_j
    \end{align*}
    and we are interested in finding non-trivial lower bounds of $\norm{t_j}$.
    We note that for $j\geq d$ we have
    \begin{align*}
        t_j &= \alpha + y G_j = \alpha + y (a_1 G_{j-1} + \ldots + a_d G_{j-d}) \\
        &= (1-A)\alpha + a_1 t_{j-1} + \ldots + a_d t_{j-d},
    \end{align*}
    or equivalently
    \begin{align*}
        t_j - a_1 t_{j-1} - \ldots - a_d t_{j-d} = (1-A) \alpha.
    \end{align*}
    Thus we find directly that
    \begin{align*}
        \max_{0\leq k\leq d} \norm{t_{j-k}} \geq \frac{\norm{(A-1) \alpha}}{A+1}.
    \end{align*}
    We observe that
    \begin{displaymath}
      0
      <
      \frac{\norm{(A-1)\alpha}}{A+1}
      \leq
      \frac{1}{2 a_1}
      \leq
      \frac{2}{3 a_1}
      ,
    \end{displaymath}
    by \eqref{eq:phi-large-deviation}
    we have
    \begin{displaymath}
      \varphi_{a_1}\left(\max_{0\leq k \leq d}\norm{t_{j-k}}\right)
      \leq
      \varphi_{a_1}\left(\frac{\norm{(A-1)\alpha}}{A+1}\right)
      ,
    \end{displaymath}
    hence by \eqref{eq:phi-gaussian-upperbound} we get
    \begin{align*}
      \varphi_{a_1}\left(\max_{0\leq k \leq d}\norm{t_{j-k}}\right)
      &\leq
      a_1 \exp\left(
        -\,\frac{\pi^2 (a_1^2-1) \norm{(A-1)\alpha}^2}{6 (A+1)^2} 
      \right)\\
      &\leq a_1 \exp\rb{-c \cdot \frac{\norm{(A-1)\alpha}^2}{d^2}},
    \end{align*}
    where we can choose for example $c = \frac{\pi^2}{32}$.
    
    Let $M := M_n(0,0)$ and we see that $M$ is the transpose of the companion matrix of the characteristic polynomial of the recursion:
    \begin{align*}
        M = \begin{pmatrix}
            a_1 & a_2 & a_3 &\cdots & a_d\\
            1 & 0 & 0 & \cdots & 0\\
            0 & 1 & 0 & \cdots & 0\\
            \vdots & & \ddots&  & 0\\
            0 & 0 & \cdots & 1 & 0
        \end{pmatrix}
    \end{align*}
    
    Clearly, $\abs{M_n(\alpha, y)} \preceq M$, where the absolute value and the inequality $\preceq$ are understood componentwise.
    Moreover, we have shown that among any $d+1$ consecutive matrices $M_n$ there is at least one for which we have
    \begin{align}\label{eq_matrix_saving}
        \abs{M_n(\alpha, y)} \preceq M - \delta E_{11},
    \end{align}
    where $\delta = a_1 \cdot\rb{1-\exp\rb{-c\cdot \frac{\norm{(A-1)\alpha}^2}{d^2}}}$ and $E_{11}$ is the matrix with all zeros apart from the entry at $1,1$ which is $1$. It remains to show that this saving in one entry gives an overall saving.

    Let $v=(1,\alpha_0^{-1},\ldots,\alpha_0^{1-d})^T$ be a right eigenvector of $M$ corresponding to $\alpha_0$. 
    Our strategy is to use the estimate
    \begin{align*}
        \abs{\mathbf{F}_{\lambda}(\alpha, y)} &= \abs{U_{\lambda}(\alpha, y) \cdot \mathbf{F}_{d-1}(\alpha, y)}
            \preceq \abs{U_{\lambda}(\alpha, y)} \cdot \abs{\mathbf{F}_{d-1}(\alpha, y)}\\
            &\preceq \abs{U_{\lambda}(\alpha, y)} \cdot (G_{d-1}, G_{d-2}, \ldots, G_0)^T\\
            &\preceq \abs{U_{\lambda}(\alpha, y)} \cdot 2 (\alpha_0^{d-1}, \alpha_0^{d-2}, \ldots, \alpha_0^0)^T
            \preceq 2 \alpha_0^{d-1} \abs{U_{\lambda}(\alpha, y)} \cdot v.
    \end{align*}
    Therefore, we are interested in estimating $\abs{U_{\mu_1, \mu_2}(\alpha, y)} \cdot v$.
    By the structure of $M$ we can see inductively for $r = 0, \ldots, d-1$ that
    \begin{align*}
        M^{r}e_1 &\succeq (a_1^{r},a_1^{r-1},\ldots,1, 0, \ldots, 0)^T.
    \end{align*}
    In particular we have
    \begin{align*}
        M^{d-1} e_1 &\succeq (a_1^{d-1},a_1^{d-2},\ldots,1)^T \succeq a_1^{d-1}v\succeq \rb{\frac23}^{d-1}\alpha_0^{d-1}v,
    \end{align*}
    where we used $a_1\leq\alpha_0\leq a_1+1$ and $a_1\geq2$. Multiplying this inequality by $M^{k-d+1}$ from the left gives for every $k\geq d-1$
    \begin{align*}
        M^ke_1\succeq \rb{\frac23}^{d-1}\alpha_0^kv.
    \end{align*}
    Next we consider the product $U_{\mu,\mu+2d} = M_{\mu+2d}\cdot M_{\mu+2d-1} \cdots M_{\mu+1}$. By the discussion above we can find $\mu+d+1\geq n\geq\mu+1$ such that $M_n$ satisfies \eqref{eq_matrix_saving}. With $k=\mu+2d-n$ and $\ell=n-\mu-1$ we have $k\geq d-1$ and $k+\ell=2d-1$. Consequently,
    \begin{align*}
        \abs{U_{\mu,\mu+2d}}v &\preceq M^k(M-\delta E_{11})M^\ell v\\
        &= \alpha_0^{2d}v-\delta M^k E_{11} \alpha_0^\ell v\\
        &= \alpha_0^{2d}v-\delta \alpha_0^{\ell} M^k e_1\\
        &\preceq \alpha_0^{2d}\rb{1-\rb{\frac23}^{d-1}\frac{\delta}{\alpha_0}}v\\
        &\preceq \alpha_0^{2d}\rb{1-c_d\norm{(A-1)\alpha}^2}v,
    \end{align*}
    where we can take $c_d=\frac{\pi^2}{64d^2}\rb{\frac23}^d$ and used $1-e^{-x}\geq x/2$ for $0\leq x \leq 1$.\\
    Altogether, we obtain for $m=\lfloor(\lambda-d+1)/(2d)\rfloor$
    \begin{align*}
        \abs{\mathbf{F}_\lambda(\alpha,y)}\preceq 2\alpha_0^\lambda\rb{1-c_d\norm{(A-1)\alpha}^2}^m v.
    \end{align*}
    In particular,
    \begin{align*}
        \abs{F_\lambda(\alpha,y)}\ll G_\lambda\exp\rb{-\frac{c_d\lambda}{2d}\norm{(A-1)\alpha}^2}.
    \end{align*}

\end{proof}

\subsection{$L^{1}$ norm estimates.}

The next lemma is inspired by the $L^1$ estimates by
Fouvry and Mauduit \cite{FouvryMauduit1996} \cite{FouvryMauduit1996_2} for the
$q$-adic case.

\begin{lemma} \label{LeM4}
    Suppose that $a_1\ge 2$. Then there exists an absolute constant $C > 0$ such that for any
    interval $B$ of length $\alpha_0^{-\mu}$  and for all $d-1\le \mu < \lambda$ have
\[
\int_B  \left\|  U_{\mu,\lambda}(\alpha,y) \right\| dy \ll \alpha_0^{-\mu}  (C \log \alpha_0) ^{\lambda-\mu}
\]
and
\[
\int_B  \left\| \frac{\partial}{\partial y}  U_{\mu,\lambda}(\alpha,y) \right\| dy \ll
\alpha_0^{\lambda-\mu}( C \log \alpha_0 )^{\lambda-\mu},
\]
where $\alpha_0$ denotes the dominant root of the characteristic polynomial, and 
the constants implied by $\ll$ may depend on $d$ and $a_1$.
\end{lemma}

\begin{proof}
    The proof runs along the lines of the methods presented 
    by Madritsch and Thuswaldner \cite{MT2019}. We adopt the notation from there.

    We consider a sequence of 
    functions $S_\lambda(y)$ that saytisfy the recurrence
\begin{equation}\label{eqSlambdarec}
    S_\lambda(y) = \sum_{j=1}^d A_{\lambda,j}(\alpha,y) S_{\lambda-j}(y)  \qquad (\lambda \ge\mu+d)
\end{equation}
    with intital values
    \[
    S_{\mu}(y), \ldots S_{\mu+d-1}(y),
    \]
    that are bounded by a constant $C_1>0$
    \[
    \max_{\mu \le j < \mu+d} |S_j(y)| \le C_1.
    \]
We note that the case $\lambda<\mu+d$ follows directly from the inital bounds. Therefore, we can assume $\lambda \geq \mu+d$ from now on.

Set 
\begin{multline*}
J_k(\mu,\lambda) = \Big\{ (j_1,\ldots,j_k) \in \{1,\ldots,d\}^k : \\ \lambda - (j_1+\cdots + j_{k-1}) 
\ge \mu+d > \lambda - (j_1+\cdots + j_{k}) \Big\}.    
\end{multline*}
By iterating (\ref{eqSlambdarec}) we get 
\[
S_\lambda(y) = \sum_{k=1}^{\lambda-\mu-d+1} 
\sum_{(j_1,\ldots,j_k) \in J_k(\mu,\lambda) } 
\prod_{\ell = 1}^k
A_{\lambda-j_1-\cdots- j_{\ell-1},j_\ell}(\alpha,y) 
S_{\lambda- j_1-\cdots - j_k}(y).
\]
Thus, we get 
\[
|S_\lambda(y) | \le C_1 \sum_{k=1}^{\lambda-\mu-d+1} 
\sum_{(j_1,\ldots,j_k) \in J_k(\mu,\lambda) } 
\prod_{\ell = 1}^k
\left| A_{\lambda-j_1-\cdots- j_{\ell-1},j_\ell}(\alpha,y) \right|.
\]

Next we set
\[
f_{\lambda,j}(y) = |A_{\lambda,j}(y)| = \min \left\{ a_j,  
\left| \frac{\sin(\pi a_j(\alpha + y G_{\lambda-j}))}{\sin(\pi(\alpha + y G_{\lambda-j}))}    \right|
\right\}
\]
and (for $b\in \Z$)
\[
I_\lambda (b) = \left[ \frac{b-a_1 \alpha}{a_1 G_\lambda}, \frac{b+1-a_1 \alpha}{a_1 G_\lambda}   \right)
\]
and observe that 
\[
m_G(j,b) = \sup_{y\in I_{\lambda-j}(b)} f_{\lambda,j}(y) = \sup_{y\in \left[\frac b{a_1}, \frac {b+1}{a_1} \right) }
\left| \frac{\sin(\pi a_jy)}{\sin(\pi y)}    \right|
\]
does not depend on $\lambda$. It is also an easy exercise to show that
\[
m_G(j) = \frac 1{a_1} \sum_{b=0}^{a_1-1} m_G(j,b)  = O( 1 + \log (a_j+1))
\]
so that
\[
m_G = \max_{1\le j\le d} m_G(j) = O(1 + \log a_1) = O(\log \alpha_0)
\]
(compare with Madritsch and Thuswaldner \cite{MT2019}).


Now suppose that $B$ is an interval of length $\alpha_0^{-\mu}$. Fix $(j_1,\ldots,j_k)\in J_k(\mu,\lambda)$ and set $n_{k-\ell}=\lambda-j_1-\cdots-j_\ell$ for $0\leq\ell\leq k$. Since $\mu\leq n_0<\mu+d$, the interval $B$ can be covered by $O(a_1\alpha_0^d)$ consecutive intervals of the form $I_{n_0}(b)$.

We also set $g_\ell = \lfloor G_{n_\ell}/G_{n_{\ell-1}} \rfloor$ and use the property that any interval of the form $I_{n_{\ell-1}}(b)$ can be covered
by $g_\ell +2$ adjacent intervals of the form $I_{n_\ell}(b')$, more precisely, there exists
an integer $c = c(b)$ with
\[
I_{n_{\ell-1}}(b) \subseteq I_{n_\ell}(c) \cup I_{n_\ell}(c+1) \cup \cdots \cup I_{n_\ell}(c+g_\ell+1). 
\]
With the help of this notation, we get
\begin{align*}
  \int_{I_{n_0}(b)} &\prod_{\ell = 1}^k
f_{\lambda-j_1-\cdots- j_{\ell-1},j_\ell}(y)\, dy  \le 
m_G(j_k,b) \int_{I_{n_0}(b)} \prod_{\ell = 1}^{k-1}
f_{\lambda-j_1-\cdots- j_{\ell-1},j_\ell}(y)\, dy \\
&\le m_G(j_k,b) \sum_{b_1 =0}^{g_1+1} \int_{I_{n_1}(c(b)+b_1)}\prod_{\ell = 1}^{k-1}
f_{\lambda-j_1-\cdots- j_{\ell-1},j_\ell}(y)\, dy \\ 
&\le m_G(j_k,b) \sum_{b_1 =0}^{g_1+1} m_G(j_{k-1},c(b) + b_1)\\
&\qquad \qquad \qquad\sum_{b_2 = 0}^{g_{2}+1}\int_{I_{n_2}(c_2(b, b_1)+b_2)}\prod_{\ell = 1}^{k-2}
f_{\lambda-j_1-\cdots- j_{\ell-1},j_\ell}(y)\, dy \\ 
&\le ... \\
&\le \frac{1}{a_1 G_{n_k-1}} m_G(j_k,b) \sum_{b_1 =0}^{g_1+1} m_G(j_{k-1},c(b) + b_1) 
\cdots \\
&\qquad \qquad \qquad \cdots \sum_{b_{k-1} = 0}^{g_{k-1}+1}
m_G(j_1,c_{k-1}(b,b_1,\ldots,b_{k-2})+b_{k-1}).
\end{align*}
As in the proof of \cite[Proposition 3.1]{MT2019} it follows that for all sufficiently large $\ell$
\[
K_\ell = \sum_{b=0}^{g_\ell+1} m_G(j_{k-\ell},c+b) \le
\frac{G_{n_\ell}}{G_{n_{\ell-1}}} (m_G(j_{k-\ell})+2).
\]
Thus, we obtain
\[
  \int_{I_{n_0}(b)}\prod_{\ell = 1}^k
f_{\lambda-j_1-\cdots- j_{\ell-1},j_\ell}(y)\, dy 
= O\left( \frac{1}{G_{n_0} }  (m_G+2)^k  \right).
\]
Since every tuple in $J_k(\mu,\lambda)$ is uniquely determined by its strictly increasing sequence of partial sums, all of which are at most $\lambda-\mu$, we have $\#J_k(\mu,\lambda)\leq\binom{\lambda-\mu}{k}$. Hence, by the above covering of $B$ and since $G_{n_0}\geq G_\mu\geq\alpha_0^\mu$, we obtain
\begin{align*}
    \int_B \abs{S_\lambda(y)}\,dy &\ll \alpha_0^{-\mu}\sum_{k=1}^{\lambda-\mu}\binom{\lambda-\mu}{k}(m_G+2)^k\\
    &\leq \alpha_0^{-\mu}(m_G+3)^{\lambda-\mu}\\
    &\ll \alpha_0^{-\mu}(C\log\alpha_0)^{\lambda-\mu},
\end{align*}
where $C>0$ is an absolute constant and the implied constant may depend on $a_1, d$ and $C_1$.

Finally we just have to observe that every entry of $U_{\mu,\lambda}(\alpha,y)$ 
is such a kind of sequence $S_\lambda(y)$, possibly with a index shift, where the
initial values depend on $a_1$ and $d$. 

To obtain the corresponding estimate for the derivative, let $g(y)$ be an entry of 
$U_{\mu,\lambda}(\alpha,y)$. We note that $g(y)$ is a trigonometric polynomial of degree at most 
$\sum_{j=\mu+1}^{\lambda}G_j\ll G_\lambda$. Choose a measurable function $h$ with $\abs{h(y)}\leq 1$ such that $h(y)g'(y)=\abs{g'(y)}$ and set
\begin{align*}
    f(t)=\int_B h(y)g(y+t)\,dy.
\end{align*}
Then $f(t)$ is again a trigonometric polynomial of degree $O(G_\lambda)$. By the Bernstein-Zygmund inequality \cite[Formula (3.18)]{Zygmund2002_ChX} 
and the preceding estimate we obtain
\begin{align*}
    \int_B\abs{g'(y)}\,dy &= \abs{f'(0)}\\
    &\ll G_\lambda\norm{f}_\infty\\
    &\leq G_\lambda\sup_{t\in\R}\int_{B+t}\abs{g(y)}\,dy\\
    &\ll \alpha_0^{\lambda-\mu}(C\log\alpha_0)^{\lambda-\mu}.
\end{align*}
The assertion follows by transfering entry-wise inequalities to 
a corresponding inequality for the norm.
This completes the proof of the lemma.
\end{proof}




\section{Proof of the main theorem}
We aim to estimate
\begin{align*}
    S_0 &= \sum_{n\leq N} e(\alpha s_G(P(n))+\gamma n) \\
    &= \sum_{m<G_{\lambda}} e(\alpha s_G(m)) \sum_{n\leq N} \frac{e(\gamma n)}{G_{\lambda}} \sum_{0\leq h < G_{\lambda}} e\rb{\frac{h (P(n)-m)}{G_{\lambda}}}\\
    &= \sum_{0\leq h < G_{\lambda}} \rb{\frac{1}{G_{\lambda}} \sum_{m<G_{\lambda}} e(\alpha s_G(m) - hm G_{\lambda}^{-1}} \rb{\sum_{n\leq N} e\rb{\frac{h P(n)}{G_{\lambda}}+\gamma n}}\\
    &= \sum_{0\leq h < G_{\lambda}} \frac{F_{\lambda}(\alpha, -h G_{\lambda}^{-1})}{G_{\lambda}}  \cdot S_{P, N}\rb{\frac{l}{r}+\beta, \gamma},
\end{align*}
where $\lambda\geq 0$ is chosen such that $G_{\lambda-1} \leq P(N) < G_{\lambda}$ and we assume that $N$ is large enough such that $P(N) = \max_{n\leq N} P(n)$.
We note that by Dirichlet's approximation modulo $1$, we can write for any $h$:
\begin{align*}
    \frac{h}{G_{\lambda}} \equiv \frac{l}{r} + \beta \bmod 1,
\end{align*}
with $r \leq R_0 = G_{\lambda}^{1/2}, \abs{\beta} < \frac{1}{r R_0}$.
We will also sometimes write $\beta = \frac{\eta}{G_{\lambda}}$ which gives $\abs{\eta} < \frac{G_{\lambda}}{rR_0} = \frac{G_{\lambda}^{1/2}}{r}$.

We split all possible choices of $r, \beta (\eta)$ into sets of the form $R\leq r < 2R, B\leq \max(1,\abs{\eta})<2B$ with the additional condition $G_{\lambda} \cdot  l/r + \eta \in \Z$. 
We denote these conditions by $r \sim R, \abs{\eta}\sim B$ and write $\abs{\beta}\sim B/G_{\lambda}$ if $\abs{\eta} \sim B$.
In particular the case $\abs{\eta}<1$ is included in the block $B=1$.
With this choice we have 
$$\frac{B}{G_{\lambda}} \leq \frac{\max(1,\abs{\eta})}{G_{\lambda}} \leq \frac{1}{rR_0} \leq \frac{1}{R R_0}.$$ 
In particular we have $RB \leq \frac{G_{\lambda}}{R_0} = G_{\lambda}^{1/2}$.
We will estimate 
\begin{align*}
    S_1(R, B) = \sum_{r\sim R} \sum_{\substack{0\le l<r\\(l,r) = 1}} \sum_{\substack{\abs{\beta}\sim B/G_{\lambda}\\l/r + \beta \in \Z/G_{\lambda}}} \frac{1}{G_{\lambda}}\abs{F_{\lambda}\rb{\alpha, -\frac{l}{r} - \beta}} \abs{S_{P, N}\rb{\frac{l}{r}+\beta, \gamma}}
\end{align*}
Here and in the following, the summation over $\beta$ is subject to the additional restriction $\abs{\beta} < 1/(r R_0)$.
We again estimate the exponential sum for $\abs{\eta}\geq 1$ using Lemma~\ref{le_H_2} to find with $C_k = (k-1)^2/2^{k-1}$
\begin{align*}
    \abs{S_{P, N}\rb{\frac{l}{r} + \beta,\gamma}} &\ll N (\log N)^{C_k} \rb{\frac{1}{N} + \frac{1}{N^k r \abs{\beta}} + r\abs{\beta} + \frac{r}{N^k}}^{1/2^k}\\
        &\ll N (\log N)^{C_k} \rb{\frac{1}{N} + \frac{1}{RB} + \frac{RB}{N^k} + \frac{R}{N^k}}^{1/2^k}\\
        &\ll N (\log N)^{C_k} \rb{\frac{1}{N^{1/2^k}} + \frac{1}{(RB)^{1/2^k}} + \frac{(RB)^{1/2^k}}{N^{k/2^k}}}\\
        &\ll N (\log N)^{C_k} \rb{\frac{1}{N^{1/2^k}}+\frac{1}{(RB)^{1/2^k}}}
\end{align*}
For $\abs{\eta}<1$ we obtain the same estimate with $B=1$ by partial summation, as in the proof of~\cite[Lemma~6.2]{Maynard2022}. Indeed, putting $\beta_0=1/(2G_\lambda)$, we have $0<\beta_0<1/r^2$ and $\abs{\beta-\beta_0}\ll N^{-k}$. Since
\begin{align*}
    \int_1^N\abs{\frac{d}{dt}e\rb{(\beta-\beta_0)P(t)}}\,dt\ll_P\abs{\beta-\beta_0}N^k\ll_P 1,
\end{align*}
partial summation and Lemma~\ref{le_H_2} give
\begin{align*}
    \abs{S_{P,N}\rb{\frac{\ell}{r}+\beta,\gamma}}
    &\ll_P\max_{2\leq x\leq N}\abs{S_{P,x}\rb{\frac{\ell}{r}+\beta_0,\gamma}}\\
    &\ll N(\log N)^{C_k}\rb{\frac1{N^{1/2^k}}+\frac1{R^{1/2^k}}}.
\end{align*}

To estimate the Fourier-Transform we first use Lemma~\ref{LeM1} to write $\mathbf{F}_{\lambda}(\alpha, y) = U_{\lambda}(\alpha, y) \mathbf{F}_{d-1}(\alpha, y)$. Thus, we have in particular
\begin{align*}
    \abs{F_{\lambda}(\alpha, y)} &= \abs{e_1^T \cdot U_{\lambda}(\alpha, y) \cdot \mathbf{F}_{d-1}(\alpha, y)} \leq \norm{U_{\lambda}(\alpha, y) \cdot \mathbf{F}_{d-1}(\alpha, y)}_{\infty}\\
    &\leq \norm{U_{\lambda}(\alpha, y)}_{\infty} \cdot \norm{\mathbf{F}_{d-1}(\alpha, y)}_{\infty}\leq \norm{U_{\lambda}(\alpha, y)}_{\infty} \cdot (a_1+1)^{d-1}.
\end{align*}

We will decompose $U_{\lambda}$ into three parts corresponding to $\lambda_1, \lambda_2, \lambda_3$ (with $\lambda = \lambda_1 + \lambda_2+\lambda_3$):
\begin{align*}
    U_{\lambda}(\alpha, y) = U_{\lambda_2+\lambda_3, \lambda}(\alpha, y) \cdot U_{\lambda_3, \lambda_2+\lambda_3} (\alpha, y) \cdot U_{\lambda_3}(\alpha, y).
\end{align*}
The rough idea is that we use the averaging over $\eta$ ($\beta$) to obtain an $L_1$ norm for the first factor and the averages over $l,d$ to obtain basically a $L_1$ norm for the third factor. The second factor will be estimated trivially.
We choose $\lambda_1$ minimal such that $4B \leq G_{\lambda_1}$ and
\begin{align*}
    \lambda_3 = \min\rb{\lambda-\lambda_1,\max\rb{d+1,\left\lfloor\frac{\log R^2}{\log\alpha_0}\right\rfloor}}
\end{align*}
and $\lambda_2=\lambda-\lambda_1-\lambda_3$. Since $B\leq G_\lambda^{1/2}$, we have $\lambda-\lambda_1\geq d+1$ for sufficiently large $N$. Furthermore, by the choice of $\lambda_1$ and since $R^2B\leq G_\lambda$, we have $\alpha_0^{\lambda_1}\asymp B$ and $\alpha_0^{\lambda_3}\asymp R^2$.
We estimate
\begin{align*}
    \sum_{r\sim R} &\sum_{\substack{0\leq l<r\\(l,r) = 1}} \sum_{\substack{\abs{\beta}\sim B/G_{\lambda}\\l/r + \beta \in \Z/G_{\lambda}}} \abs{F_{\lambda}\rb{\alpha, -\frac{l}{r} - \beta}}\\
    &\ll \sum_{r\sim R} \sum_{\substack{0\leq l<r\\(l,r) = 1}} \sum_{\substack{\abs{\beta}\sim B/G_{\lambda}\\l/r + \beta \in \Z/G_{\lambda}}} \norm{U_{\lambda_2+\lambda_3, \lambda}(\alpha, -\frac{l}{r} -\beta)}_{\infty} \norm{U_{\lambda_3, \lambda_2+\lambda_3} (\alpha, -\frac{l}{r} -\beta)}_{\infty} \\
    &\qquad \qquad \qquad \qquad \qquad \qquad \cdot\norm{U_{\lambda_3}(\alpha, -\frac{l}{r} -\beta)}_{\infty}\\
    &\leq \sum_{r\sim R} \sum_{\substack{0\leq l<r\\(l,r) = 1}} \sup_{\abs{\epsilon}<2B/G_{\lambda}}  \norm{U_{\lambda_3, \lambda_2+\lambda_3} (\alpha, -\frac{l}{r} -\epsilon)}_{\infty} \norm{U_{\lambda_3}(\alpha, -\frac{l}{r} -\epsilon)}_{\infty} \cdot\\
    &\qquad \cdot \sum_{\substack{\abs{\beta}\sim B/G_{\lambda}\\l/r + \beta \in \Z/G_{\lambda}}} \norm{U_{\lambda_2+\lambda_3, \lambda}(\alpha, -\frac{l}{r} -\beta)}_{\infty}
\end{align*}
We note that for fixed $l, r$ the possible values of $\beta$ are $1/G_\lambda$ well spaced and contained in the interval $I=[-2B/G_\lambda,2B/G_\lambda]$. By our choice of $\lambda_1$ we have
\begin{align*}
    \abs{I}=\frac{4B}{G_\lambda}\leq\frac{G_{\lambda_1}}{G_{\lambda}} \leq 2\alpha_0^{-\lambda_2-\lambda_3}.
\end{align*}
Hence, $I$ can be covered by at most two intervals of length $\alpha_0^{-\lambda_2-\lambda_3}$.
We denote temporarily by $g(x)$ one fixed entry of $U_{\lambda_2+\lambda_3, \lambda}(\alpha, x)$.
Then we have by Lemma~\ref{le_discrete_sum_local} and Lemma~\ref{LeM4}
\begin{align*}
    \sum_{\substack{\abs{\beta}\sim B/G_{\lambda}\\l/r + \beta \in \Z/G_{\lambda}}} \abs{g\rb{-\frac{l}{r} -\beta}} &\leq 2 G_{\lambda} \int_{-2B/G_{\lambda}}^{2B/G_{\lambda}} \abs{g\rb{-\frac{l}{r} -x}} dx \\
    &\qquad+ \int_{-2B/G_{\lambda}}^{2B/G_{\lambda}} \abs{\frac{\partial}{\partial x} g\rb{-\frac{l}{r} -  x}} dx\\
    &\ll 2 G_{\lambda}  \alpha_0^{-\lambda_2-\lambda_3} (C \log \alpha_0)^{\lambda_1} + \alpha_0^{\lambda_1} (C \log \alpha_0)^{\lambda_1}\\
    &\ll \alpha_0^{\lambda_1} (C \log \alpha_0)^{\lambda_1}.
\end{align*}
By summing over all entries we obtain
\begin{align*}
    \sum_{\substack{\abs{\beta}\sim B/G_{\lambda}\\l/r + \beta \in \Z/G_{\lambda}}} \norm{U_{\lambda_2+\lambda_3, \lambda}(\alpha, -\frac{l}{r} -\beta)}_{\infty} \ll \alpha_0^{\lambda_1} (C \log \alpha_0)^{\lambda_1}.
\end{align*}

We estimate $\norm{U_{\lambda_3, \lambda_2+\lambda_3}}_{\infty}$ trivially by $\norm{M^{\lambda_2}}_{\infty}$ which can be shown to be at most $2d  \alpha_0^{\lambda_2}$: we use $M \cdot \mathbf{1} = \mathbf{1} + (A-1) e_1$. Therefore, we have $M^n \mathbf{1} = \mathbf{1} + (A-1) \sum_{j=0}^{n-1} M^j e_1$. We then use the right eigenvector $v = (1, \alpha_0^{-1}, \ldots, \alpha_0^{1-d})$ which is (componentwise) larger or equal to $e_1$ and (componentwise) smaller or equal to $\mathbf{1}$. Thus we have the bound $\norm{M^n}_{\infty} \leq 1 + (A-1) \frac{\alpha_0^n-1}{\alpha_0-1} \leq (A-1) \frac{\alpha_0^n}{\alpha_0-1} \leq 2d \alpha_0^n$.
Hence it only remains to estimate
\begin{align*}
    \sum_{r\sim R} \sum_{\substack{0\leq l<r\\(l,r) = 1}} \sup_{\abs{\epsilon}<2B/G_{\lambda}}  \norm{U_{\lambda_3}\rb{\alpha, -\frac{l}{r} -\epsilon}}_{\infty}.
\end{align*}
We recall that $\frac{B}{G_{\lambda}} \leq \frac{1}{R_0 R}$ and one can show that the points $\frac{l}{r}$ for $r\sim R, 0\leq l<r, (l,r) = 1$ are $\frac{1}{4R^2}$ well spaced modulo $1$.
Indeed, for any two distinct reduced fractions $l_1/r_1$ and $l_2/r_2$ in $[0,1)$ with $r_1,r_2\sim R$, we have
\begin{align*}
    \norm{\frac{l_1}{r_1}-\frac{l_2}{r_2}} \geq \frac{1}{r_1r_2}\geq\frac{1}{4R^2}.
\end{align*}
Therefore, we can apply Lemma~\ref{le_discrete_sum_3} (with $K\ll 1$) together with Lemma~\ref{LeM4} to estimate each entry of $U_{\lambda_3}$ by
\begin{align*}
    \ll R^2 (C \log \alpha_0)^{\lambda_3} + \alpha_0^{\lambda_3} (C \log \alpha_0)^{\lambda_3}.
\end{align*}


Recalling that $\alpha_0^{\lambda_3}\asymp R^2$, we obtain in total
\begin{align*}
    S_1(R, B) &\ll N (\log N)^{C_k} \rb{\frac{1}{N^{1/2^k}}+\frac{1}{(RB)^{1/2^k}}} \frac{1}{G_{\lambda}} \alpha_0^{\lambda_1} (C \log \alpha_0)^{\lambda_1} 2d \alpha_0^{\lambda_2} \\
    &\qquad \qquad \cdot \alpha_0^{\lambda_3} (C\log \alpha_0)^{\lambda_3}\\
        &\ll N (\log N)^{2} \rb{\frac{1}{N^{1/2^k}}+\frac{1}{(RB)^{1/2^k}}} (RB)^{2\eta(\alpha_0)},
\end{align*}
with $\eta(\alpha_0) = \log(C\log \alpha_0)/\log(\alpha_0)$.
In particular we have a non-trivial saving if $a_1\leq \alpha_0$ is large enough that e.g. $\eta(\alpha_0) < 1/(k \cdot 2^{k+2})$. In this case we have
\begin{align}\label{eq_estimate_S_0}
    S_1 \ll N (\log N)^{2} \rb{N^{-1/2^{k+1}} + (RB)^{-1/2^{k+1}}}.
\end{align}

Thus, we introduce a parameter $L$ and estimate for $R,B<L$ the sum $S_0$ via
\begin{align*}
    S_1(R, B) \ll R^2B G_{\lambda}^{-c \norm{(A-1)\alpha}^2} N,
\end{align*}
where, by Lemma~\ref{le_infty} and the inequality $G_{\lambda} \leq (a_1+1)^{\lambda}$, we may take $c=\frac{c_0(d)}{\log (a_1+1)}$ for some $c_0(d)>0$.
This contributes in total at most
\begin{align*}
    \ll L^3 N \alpha_0^{-c\norm{(A-1)\alpha}^2 \lambda} \asymp L^3 N (N^k)^{-c \norm{(A-1)\alpha}^2}.
\end{align*}
Thus, we choose for example 
\begin{align*}
    L = \lfloor N^{k c \norm{(A-1)\alpha}^2/4}\rfloor.
\end{align*}
to get a contribution to $S_0$ of at most
\begin{align*}
    \ll N^{1-kc\norm{(A-1)\alpha}^2/4}.
\end{align*}
For the remaining values of $R,B$ we use the estimate~\eqref{eq_estimate_S_0} (we only need to take $O(\log(N))$ values of $R,B$ each) to get a contribution to $S_0$ of
\begin{align*}
    \ll N (\log N)^{4} (N^{-1/2^{k+1}}+ N^{-kc \norm{(A-1)\alpha}^2/(4\cdot 2^{k+1})}).
\end{align*}
Together with the trivial estimate $\abs{S_0}\leq N$ we have in total
\begin{align*}
    \abs{S_0} &\leq N^{3/4} \abs{S_0}^{1/4} \ll N\log N \rb{N^{-1/2^{k+3}} + N^{-kc\norm{(A-1)\alpha}^2/2^{k+5}}}\\
    &\ll N^{1-c'\norm{(A-1)\alpha}^2}\log N,
\end{align*}
where we used $\norm{(A-1)\alpha}\leq 1/2$ and set $c'=\min(16,kc)/2^{k+5}$. This completes the proof.


\bibliographystyle{abbrv}
\bibliography{biblio}

\end{document}